\documentclass[11pt]{amsart}

\usepackage[margin=1in]{geometry}
\usepackage{mathtools}
\usepackage[shortlabels]{enumitem}
\usepackage{graphicx}

\usepackage{hyperref,xcolor}
\hypersetup{
    colorlinks,
    linkcolor={red!50!black},
    citecolor={blue!50!black},
    urlcolor={blue!80!black}
}

\usepackage{algorithm}
\usepackage{algpseudocode} 

\theoremstyle{definition}
\newtheorem{theorem}{Theorem}[section]

\theoremstyle{remark}

\numberwithin{equation}{section}

\newcommand{\tp}{{\scriptscriptstyle\mathsf{T}}}
\newcommand{\pp}{{\scriptscriptstyle++}}
\newcommand{\norm}[1]{\lVert#1\rVert}
\newcommand{\diag}{\operatorname{diag}}

\newcommand{\R}{\mathbb R}

\begin{document}
\title{The numerical optimizer's ADAM}

\author{Lek-Heng Lim}
\author{Xinran Liu}
\author{Tianyun Tang}
\address{Computational and Applied Mathematics Initiative, University of Chicago, Chicago, IL 60637}
\email{lekheng, xinran66, tianyuntang@uchicago.edu}

\maketitle

It is probably fair to say that, in the age of AI, when measured by actual computational expenditure \cite{deepseek2025v3, grattafiori2024llama, meta2024llama, lim2026noah}, the most widely used optimization algorithm is \textsc{adam} \cite{kingma2015adam}, or Adaptive Moment Estimation.  The article in which the algorithm first appeared has now been cited more than 250,000 times. Indeed, the \textsc{gd} in \textsc{sgd} or Stochastic Gradient Descent \cite{robbins1951stochastic} is not plain vanilla gradient descent but nearly always \textsc{adam}. An algorithm so influential deserves a careful deconstruction. In so doing, one quickly realizes that \textsc{adam} embodies many old-school ideas from numerical linear algebra and numerical optimization, even if its original motivation may have come from machine learning, notably AdaGrad \cite{duchi2011adagrad} and RMSProp \cite{tieleman2012rmsprop}.

To better understand \textsc{adam}, we will reconstruct it from ground up by piecing together these old but timeless ideas. In the process, we will arrive at a variant of \textsc{adam} that we call \textsc{noah}, for the Numerical Optimizer’s \textsc{adam} with Hessian. \textsc{noah} is to \textsc{adam} what Newton method is to gradient descent. It has the look and feel of an optimization algorithm from the last century, and is fully in line with classical design guidelines in numerical analysis. \textsc{adam} may then be viewed as an adaptation of \textsc{noah} for extreme-scale problems, and this adaptation itself uses a vintage idea. When presented in this manner, we will see that \textsc{adam} is a very natural algorithm, one that could have been discovered by numerical optimizers of the past century. These observations are of course made in hindsight, and presumably unbeknownst to the inventors of \textsc{adam}, who deserve complete credit for creating one of the most successful optimization algorithms of all time.

We will first present the two algorithms and then discuss how each step is motivated by an age-old idea in numerical analysis. Vectors are boldfaced, matrices are uppercase, and the objective $f:\R^n\to\R$ is differentiable. We write $\mathbb{S}^n$ and $\mathbb{S}^n_\pp$ for the space of symmetric matrices and the positive definite cone respectively. 

\begin{algorithm}[htbp]
\caption{NOAH}
\label{alg:full-adam}
\small
\begin{algorithmic}[1]
\Statex \textbf{Input:} $\mathbf{x}_1\in\R^n$, decay rates $\alpha, \beta \in[0,1)$, step size $\gamma>0$, regularization parameter $\lambda>0$
\Statex \textbf{Initialize:} weighted gradient $\boldsymbol{\mu}_0=\mathbf{0}$, weighted approximate Hessian $\Sigma_0=0$
\Statex \textbf{for} $k=1,2,3,\ldots$ \textbf{do}
\State compute gradient:
$\mathbf{g}_k=\nabla f(\mathbf{x}_k)$
\label{step:full:gradient}
\State Richardson:
$\boldsymbol{\mu}_k
=\alpha\boldsymbol{\mu}_{k-1}+(1-\alpha)\mathbf{g}_k$
\label{step:full:momentum}
\State Gauss--Newton rank-one update:
$\Sigma_k
=\beta\Sigma_{k-1}+(1-\beta)\mathbf{g}_k\mathbf{g}_k^\tp$
\label{step:full:second-moment}
\State Cholesky:
$R_k^\tp R_k = \Sigma_k/(1-\beta^k)$
\label{step:full:factor}
\State regularize and forward substitute:
$(R_k + \lambda I)^\tp \mathbf{p}_k
=\boldsymbol{\mu}_k/(1-\alpha^k)$
\label{step:full:solve}
\State update iterate:
$\mathbf{x}_{k+1}=\mathbf{x}_k-\gamma\mathbf{p}_k$
\label{step:full:update}
\Statex \textbf{end for}
\end{algorithmic}
\end{algorithm}

The steps in \textsc{noah}, if implemented properly, would all be at most $O(n^2)$; this includes the Cholesky factorization in Step~\ref{step:full:factor}, which can be updated from one step to the next. For moderate-sized problems, we will see that \textsc{noah} is a viable alternative to standard optimization algorithms like quasi-Newton methods. But to be practical in exceedingly large-scale problems like those arising from the training of modern AI models, one inevitably needs an algorithm that is at most $O(n)$ in every step. \textsc{adam}, as presented in Algorithm~\ref{alg:diagonal-adam}, is a modification of \textsc{noah} that achieves this, when properly implemented.

\begin{algorithm}[htbp]
\caption{ADAM}
\label{alg:diagonal-adam}
\small
\begin{algorithmic}[1]
\Statex \textbf{Input:} $\mathbf{x}_1\in\R^n$, decay rates $\alpha, \beta \in[0,1)$, step size $\gamma>0$, regularization parameter $\lambda>0$
\Statex \textbf{Initialize:} weighted gradient $\boldsymbol{\mu}_0=\mathbf{0}$, weighted approximate Hessian $\Sigma_0=0$
\Statex \textbf{for} $k=1,2,3,\ldots$ \textbf{do}
\State compute gradient:
$\mathbf{g}_k=\nabla f(\mathbf{x}_k)$
\label{step:diagonal:gradient}
\State Richardson:
$\boldsymbol{\mu}_k
=\alpha\boldsymbol{\mu}_{k-1}+(1-\alpha)\mathbf{g}_k$
\label{step:diagonal:momentum}
\State Gauss--Newton rank-one update:
$\Sigma_k
=\beta\Sigma_{k-1}+(1-\beta)\mathbf{g}_k\mathbf{g}_k^\tp$
\label{step:diagonal:second-moment}
\algrenewcommand{\alglinenumber}[1]{\footnotesize #1$'$:}
\State incomplete Cholesky:
$D_k^2=\diag(\Sigma_k)/(1-\beta^k)$
\label{step:diagonal:scale}
\State regularize and solve:
$(D_k+\lambda I)\mathbf{p}_k
=\boldsymbol{\mu}_k/(1-\alpha^k)$
\label{step:diagonal:solve}
\algrenewcommand{\alglinenumber}[1]{\footnotesize #1:}
\State update iterate:
$\mathbf{x}_{k+1}=\mathbf{x}_k-\gamma\mathbf{p}_k$
\label{step:diagonal:update}
\Statex \textbf{end for}
\end{algorithmic}
\end{algorithm}

\section{Deconstruction}\label{sec:discussion}

These two simple six-step algorithms embody some timeless principles used in the design of numerical algorithms, which are by now textbook materials and part of the numerical analysis orthodoxy. Indeed, we will mostly point to standard textbooks as we go over them below.

\subsection*{Multistep} In both algorithms, Steps~\ref{step:full:momentum} and \ref{step:full:second-moment} give
\begin{equation}\label{eq:musig}
\boldsymbol{\mu}_k = (1-\alpha)\sum_{j=1}^{k}\alpha^{k-j}\mathbf{g}_j,\qquad
\Sigma_k = (1-\beta)\sum_{j=1}^{k}\beta^{k-j}\mathbf{g}_j\mathbf{g}_j^\tp.
\end{equation}
This is an idea as old as numerical analysis: Information from the previous iterates are useful and should not be discarded entirely, but decreasingly weighted  depending on how far back they were computed \cite[Chapter~2]{iserles2008first}. In numerical optimization, conjugate gradient methods take a weighted combination of previously computed gradients \cite[Section~5.2]{nocedal2006numerical} and quasi-Newton methods take a weighted combination of previously computed approximate Hessians \cite[Sections~6.2]{nocedal2006numerical}. \textsc{noah} and \textsc{adam} do both. The weighted combinations in \eqref{eq:musig} are called first and second moment estimates respectively in machine learning lingo. Multistep methods are common outside optimization too; Adams--Bashforth methods in numerical ODEs  \cite[Chapter~2]{iserles2008first}, Richardson and Chebyshev iterations in numerical linear algebra \cite[Sections~11.2.8]{golub2013matrix} are some prominent examples. Indeed, Step~\ref{step:full:momentum} reduces to Richardson iteration when $f(\mathbf{x}) = \frac12 \lVert A\mathbf{x} - \mathbf{b} \rVert^2$.

\subsection*{Rank-one updates} Early designers of quasi-Newton methods had faced the ``cheap, good, fast---pick two'' dilemma \cite{broyden2000discovery}: For general  $A\in\mathbb{S}_\pp^n$, $\mathbf{s}$, $\mathbf{y}\in\mathbb{R}^n$, any update $B\in\mathbb{S}^n$ can satisfy at most two out of three desirable properties:
\begin{enumerate}[\upshape (i)]
\item\label{it:r1} rank-one update: $B = A+\mathbf{u}\mathbf{v}^\tp$;
\item\label{it:ps} positive definiteness: $B \in \mathbb{S}_\pp^n$;
\item\label{it:sc} secant equation: $B\mathbf{s} = \mathbf{y}$.
\end{enumerate}
If we drop \ref{it:r1}, we obtain \textsc{bfgs}, \textsc{dfp}, and other rank-two quasi-Newton updates \cite[Sections~6.1]{nocedal2006numerical}. If we drop \ref{it:ps}, we obtain the symmetric rank-one or \textsc{sr}\oldstylenums{1} update, a somewhat unpopular method precisely because it fails to be positive definite \cite[Section~6.2]{nocedal2006numerical}. If we drop \ref{it:sc}, we obtain \textsc{noah}. Although $\Sigma_k$ in Step~\ref{step:full:momentum} does not satisfy the secant equation, it is still a legitimate approximate Hessian as we explain next.

\subsection*{Gauss--Newton}  In a nonlinear least squares problem with an objective of the form $f = f_1^2 + \dots + f_m^2$, the Gauss--Newton method \cite[Section~10.3]{nocedal2006numerical} approximates second derivatives of $f$ by dropping terms involving second derivatives of $f_k$'s, i.e.,
\[
\frac12 \frac{\partial^2 f}{\partial x_i \partial x_j} = \sum_{k=1}^m \left( \frac{\partial f_k}{\partial x_i}\frac{\partial f_k}{\partial x_j} +  f_k \frac{\partial^2 f_k}{\partial x_i \partial x_j} \right) \approx \sum_{k=1}^m \frac{\partial f_k}{\partial x_i}\frac{\partial f_k}{\partial x_j},
\]
keeping only first derivatives; and when $m = 1$, this becomes $\mathbf{g}_k\mathbf{g}_k^\tp$. Thus using $\mathbf{g}_k\mathbf{g}_k^\tp$  in forming $\Sigma_k$ in Step~\ref{step:full:second-moment}, which evidently preserves positive semidefiniteness, may be regarded as giving an approximate Hessian in the Gauss--Newton sense.

\subsection*{Cholesky} The Cholesky factorization $\Sigma=R^\tp R$ is the cheapest of the six basic matrix factorizations \cite{stewart2000decompositional} and is stable to compute without pivoting \cite[Sections~4.2.3--4.2.6]{golub2013matrix}, with the caveat that $\Sigma$ must be positive definite. The spectral condition numbers satisfy $\kappa_2(R)=\sqrt{\kappa_2(\Sigma)}$ so $R$ is invariably better conditioned than $\Sigma$. A consequence is that scaling with $R$ in Step~\ref{step:full:solve} gives a smaller worst-case amplification of roundoff errors than scaling with $\Sigma$. In numerical linear algebra, one prefers Cholesky factor to matrix square root as the former may be computed with direct algorithms in finitely many steps while the latter may only be approximated with iterative algorithms. Another reason is that, with the Cholesky factor, a linear system like the one in Step~\ref{step:full:solve} may be quickly solved with forward substitution.

\subsection*{Updating matrix factorizations} Yet a third reason for favoring a Cholesky factor is that it permits updating. The matrix $R_{k+1}$ in Step~\ref{step:full:factor} may be obtained from $R_k$ in $O(n^2)$ steps using Givens rotations \cite[Section~6.5.4]{golub2013matrix}. 

\subsection*{Regularization} Note that $R_k$ is generally not positive definite, i.e., we may have $\mathbf{x}^\tp R_k \mathbf{x} < 0$ for some $\mathbf{x} \in \mathbb{R}^n$. So $\mathbf{p}_k$ in Step~\ref{step:full:solve} may not be a descent direction without the $\lambda I$ term. Fortunately, $R_k + \lambda I$ can always be made positive definite by choosing $\lambda > 0$ large enough 
\cite[Section 3.4]{nocedal2006numerical}. The diagonal regularization in Step~\ref{step:full:factor} is with this in mind.

\subsection*{Standardization} The search direction in Step~\ref{step:full:solve} resembles statistical standardization, i.e., $z = (x - \mu)/\sigma$ in the univariate case. Note that we divide by a standard deviation, rather than a variance. In the multivariate case, the Cholesky factor $R$ plays the role of standard deviation $R^\tp R = \Sigma$ and we obtain $\mathbf{z} = R^{-\tp}(\mathbf{x} - \boldsymbol{\mu})$, which arises in generalized least squares problems \cite[Section~6.1.2]{golub2013matrix}. This would have been the search direction computed in Steps~\ref{step:full:factor} and \ref{step:full:solve} if we drop the decay rates and regularization parameter.

\subsection*{Diagonal approximation}  For extremely high values of $n$ where anything beyond $O(n)$ is out of the question, Step~\ref{step:diagonal:scale}$'$ in \textsc{adam} replaces Step~\ref{step:full:factor} in \textsc{noah} with a diagonal approximation. This, too, is an old idea from quasi-Newton methods \cite{GilbertLemarechal1989,ZhuNazarethWolkowicz1999}, where one retains just the diagonal of the approximate Hessian to reduce storage from $O(n^2)$ to $O(n)$.

\subsection*{Incomplete Cholesky} Another way to regard Step~\ref{step:diagonal:scale}$'$ is as an extreme form of incomplete Cholesky, a classical way to preserve sparsity, thus capping both storage and computations, by dropping entries during factorization \cite[Sections~10.3.1 and~10.8.2]{saad2003iterative}.  Step~\ref{step:diagonal:scale}$'$ is the only step in \textsc{adam} that deviates from \textsc{noah}, noting that Step~\ref{step:diagonal:solve}$'$ in \textsc{adam} is identical to Step~\ref{step:full:solve} in \textsc{noah}, just applied to a different result from the previous step.

\section{Variations between adam and noah}\label{sec:var}

By taking the view that \textsc{adam} is an adaptation of \textsc{noah} in the face of extreme-sized problems, we see how \textsc{adam} may be improved in ways that do not compromise its efficacy for such problems. To put it concisely,
\[
\text{\textsc{adam}} = \text{diagonal \textsc{noah}},
\]
whereby the $\Sigma_k$ in \textsc{noah} is approximated by the diagonal matrix $\widetilde{\Sigma}_k = (1 - \beta^k) D_k^2$ in \textsc{adam}. Gradient descent may similarly be regarded as a diagonal approximation of Newton method, whereby the Hessian is approximated by the diagonal matrix $\frac{1}{\alpha_k} I$ with $\alpha_k > 0$ the step size.

Just as there is a whole spectrum of different methods between gradient descent and Newton method, one may conceive of a myriad of methods that interpolate between \textsc{adam} and \textsc{noah}. The most appealing ones are those that preserve the $O(n)$-cost of \textsc{adam}. We will discuss two: tridiagonal \textsc{noah} and block diagonal \textsc{noah}, where we choose the approximant $\widetilde{\Sigma}_k$ to be tridiagonal and $2 \times 2$-block diagonal respectively, replacing the diagonal approximant $ (1 - \beta^k) D_k^2$ in  Step~\ref{step:diagonal:scale}$'$ of \textsc{adam}. These methods are not as straightforward as they sound; one complication is that $\widetilde{\Sigma}_k$ may no longer be positive definite. Nevertheless, this and other difficulties may be readily overcome by drawing on yet other classic ideas in numerical optimization and numerical linear algebra, which we review below.

\subsection*{Modified Cholesky} This is a method that modifies the diagonal of a potentially non-positive definite $\widetilde{\Sigma}_k$, turning it into a positive definite matrix, and at the same time computes the Cholesky factorization of this new matrix \cite[Section~4.4]{gill1981practical}. The method gives
\[
\widetilde{\Sigma}_k/(1-\beta^k)+\Delta_k=R_k^\tp R_k,
\]
where the entries of the diagonal matrix $\Delta_k$ are chosen as the factorization proceeds to keep the pivots positive. 

\subsection*{Banded and block approximations} The diagonal approximation used in  Step~\ref{step:diagonal:scale}$'$ of \textsc{adam} may be too extreme. There is a whole range of more measured options for $\widetilde{\Sigma}_k$ using banded or block or block-banded approximants \cite[Sections~10.7, 12.1, and 14.4]{saad2003iterative}. We choose the simplest cases for illustration, with bandwidth $w = 3$ or block size $b = 2$ respectively. 

In terms of time and memory complexities, a banded matrix of fixed bandwidth $w$ is little different from a diagonal one --- the updating, refactoring, and solving all retain the attractive $O(n)$ cost \cite[Sections~4.3.5--4.3.6]{golub2013matrix}. While a full rank-one update would create entries outside the band, in practice we update only entries within the band and recompute Cholesky factors using modified Cholesky in $O(n)$ operations.

In terms of parallelizability, a block diagonal matrix permits an independent rank-one update for each block. For block sizes at most $b$, the total update cost is $O(nb)$, versus $O(nb^2)$ for refactoring all blocks; when $b$ is a fixed constant, both are $O(n)$ \cite[Sections~4.3.5 and~6.5.4]{golub2013matrix}.

\subsection*{Diagonal shift} A tridiagonal symmetric positive definite matrix has a bidiagonal Cholesky factor after any necessary diagonal pivot modifications. However, the tridiagonal $\widetilde{\Sigma} = \operatorname{tridiag}(\Sigma)$ of a symmetric positive definite $\Sigma$ may not be positive definite. In theory, this is easy to fix by modifying the diagonal of $\widetilde{\Sigma}$ before factorization: Choose a $\lambda > 0$ so that $\widetilde{\Sigma} + \lambda I$ is strictly diagonally dominant with positive diagonal; such a matrix is automatically positive definite \cite[Theorem~7.2.1]{golub2013matrix}. In practice, we may not have access to every entry of $\widetilde{\Sigma}$ all at once (e.g., because of interleaving, see below), a situation that calls for modified Cholesky.

\subsection*{Descent correction} Apart from the case of \textsc{adam} where $\widetilde{\Sigma}_k$ is a diagonal matrix, the Cholesky factor $R_k$, whether obtained through a standard Cholesky, an incomplete Cholesky, or a modfied Cholesky, will be nonsymmetric. So its inverse need not give a descent direction. One way to remedy this is to modify the diagonal of its symmetrization \cite[Section~3.4]{nocedal2006numerical}: Choose a diagonal matrix $\Delta_k\succeq\lambda I$ so that
\begin{equation}\label{eq:shifted-factor}
\widetilde{R}_k=R_k+\Delta_k, \qquad (\widetilde{R}_k+\widetilde{R}_k^\tp)/2\succeq\lambda I.
\end{equation}
The corrected upper triangular factor $\widetilde{R}_k$ is then used in place of $R_k +\lambda I$ in Step~\ref{step:full:solve}. We discuss other strategies for descent correction in \cite{lim2026noah}.

\subsection*{Interleaving} In iterative algorithms, it is usually good practice to immediately start computing the next step as soon as we have accumulated enough information to do so; we do not wait for the current step to be completed. This idea is used notably in Krylov subspace methods where one interleave the projection of the columns of a matrix $A$ with the orthogonalization of the Krylov basis $\mathbf{b}, A\mathbf{b}, A^2 \mathbf{b}, \ldots$ \cite[Section~3.3]{vandervorst2003iterative}. In fact, this idea also underlies \textsc{sgd} --- we want to start making progress before we even get to see the entire objective function.

Likewise, Steps~\ref{step:full:factor} and~\ref{step:full:solve} could and should be interleaved, when the required corrections are available: each completed column of the upper triangular factor permits the next forward-substitution step. For \eqref{eq:shifted-factor}, interleaving is possible when the diagonal corrections are available during factorization. This uses the classical idea of modifying pivots during factorization \cite{gill1981practical}.

\subsection*{Restarting and limiting memory} The $\boldsymbol{\mu}_k$ and $\Sigma_k$ in \eqref{eq:musig} depend on a full list of past gradients $\mathbf{g}_1,\dots,\mathbf{g}_k$. When the list gets too long, we simply drop the earlier ones and just keep a truncated list of the $h$ most recent gradients for some fixed number $h$, the history length. This is the celebrated idea behind ``restarting'' in Krylov subspace methods \cite[Section~6.5.5]{saad2003iterative} and ``limited memory'' in quasi-Newton methods \cite[Section~7.2]{nocedal2006numerical}. Both may be used in conjunction with \textsc{noah} and its variants: We may periodically restart the algorithm by initializing $\mathbf{x}_1$ with the most recent iterate. We may limit memory by summing over $i = k -h + 1,\dots,k$ in \eqref{eq:musig} as soon as $k > h$; in this case, the Cholesky factor of $\Sigma_k$ would need to be \emph{downdated} to reflect the removal of the  $\mathbf{g}_{k-h} \mathbf{g}_{k-h}^\tp$ term \cite[Section~6.5.4]{golub2013matrix}.

\section{Convergence}

We state a convergence theorem showing that under standard assumptions, \textsc{noah} converges for a wide range of $\widetilde{R}_k$, including \textsc{adam} as the special case with $\widetilde{R}_k=D_k+\lambda I$ in \eqref{eq:shifted-factor}. We denote both the $2$-norm for vectors and the spectral norm for matrices by $\lVert \,\cdot\,\rVert$. 

\begin{theorem}\label{thm:convergence}
Let $f$ be bounded below and $\nabla f$ be $\mu$-Lipschitz continuous. Let $\lambda>0$ and $\alpha,\beta\in[0,1)$ be fixed. If $\widetilde{R}_k$ is obtained according to \eqref{eq:shifted-factor}, with both  $\widetilde{R}_k$ and $\widetilde{R}_k^{-1}$ uniformly bounded independently of the iteration $k$ and step size $\gamma$, then Algorithm~\ref{alg:full-adam} with $\widetilde{R}_k$ in place of $R_k + \lambda I$ in Step~\ref{step:full:solve} satisfies
\[
\lim_{k\to \infty} \norm{\nabla f(\mathbf{x}_k)} = 0, \qquad
\min_{k=1,\dots, m}\norm{\nabla f(\mathbf{x}_k)}^2= O(m^{-1})
\]
for a sufficiently small fixed step size $\gamma>0$.
\end{theorem}

The proof is based on and generalizes the one in \cite[Section~5.3]{li2023convergence}, with additional bounds
\[
\norm{\widetilde{R}_k^{-1}}\le c_1,
\qquad
\mathbf{g}_k^\tp\mathbf{p}_k\ge c_2 \norm{\mathbf{g}_k}^2- c_1 \norm{\mathbf{g}_k}\norm{\widetilde{R}_k^\tp\mathbf{p}_k-\mathbf{g}_k},
\]
for fixed $c_1,c_2>0$. We give a complete proof in \cite{lim2026noah}.

The uniform boundedness assumption in Theorem~\ref{thm:convergence} can  be ensured in practice with factorization safeguards and regularization. Since the bias-corrected second moment is a convex average of gradient outer products, bounded gradients bound its full or block Cholesky factor. The same holds for modified or incomplete Cholesky factorizations when their correction or residual is uniformly bounded. The diagonal shift $\Delta_k=(\lambda+\norm{R_k})I$ in \eqref{eq:shifted-factor} then bounds $\widetilde{R}_k$ and gives $\norm{\widetilde{R}_k^{-1}}\le1/\lambda$.

\section{Numerical experiments}

We compare \textsc{adam} with the tridiagonal \textsc{noah} and  $2\times2$-block \textsc{noah} described in Section~\ref{sec:var}. Our implementation uses every idea in Section~\ref{sec:discussion} and \ref{sec:var} with the exception of restarting/limiting memory. We run our experiments on 20 structured synthetic logistic regression problems in $\mathbb{R}^{16}$, with data generated by the \textsc{bbob} functions \cite{hansen2009bbob}. Each instance has $m=1{,}536$ training observations and $32{,}768$ independent test observations. We minimize
\begin{equation}\label{eq:experiment-objective}
 f(\mathbf{x})=\frac{1}{m}\sum_{j=1}^m\log\bigl(1+\exp(-y_j\mathbf{a}_j^\tp\mathbf{x})\bigr)
 +\frac{10^{-6}}{2}\norm{\mathbf{x}}^2
\end{equation}
using exact gradients and starting from the same initial point. Block \textsc{noah} retains eight consecutive $2\times2$ moment blocks; tridiagonal \textsc{noah} retains the diagonal and first off-diagonal entries.

We stop when $[f(\mathbf{x}_{k+1})-f_{\mathrm{ref}}]/[f(\mathbf{x}_1)-f_{\mathrm{ref}}]\le10^{-3}$, checked after every update, with a cap of 1,200 updates. The reference value $f_{\mathrm{ref}}$ is obtained from a solution using high-accuracy \textsc{bfgs}. All three methods reach this target in all 20 instances. Table~\ref{tab:coupled-logistic} reports median results, with process CPU times measured on an Apple M3 Max laptop; test data are used only for scoring.

\begin{table}[!ht]
\centering
\caption{Median results at the $10^{-3}$ target. CPU times are milliseconds; classification errors are percentages.}
\label{tab:coupled-logistic}
\small
\begin{tabular}{lrrrr}
\hline
Method & Updates & CPU & Train error & Test error \\
\hline
\textsc{adam} & 61.5 & 1.5850 & 38.09 & 39.30 \\
$2\times2$-block \textsc{noah} & 22.5 & 0.5720 & 37.96 & 39.32 \\
Tridiagonal \textsc{noah} & 53.5 & 1.3375 & 37.96 & 39.31 \\
\hline
\end{tabular}
\end{table}

\begin{figure}[!ht]
\centering
\caption{Fraction of the 20 instances reaching the $10^{-3}$ target by each CPU time, using medians over nine repetitions. The time axis is logarithmic.}
\includegraphics[width=.72\linewidth]{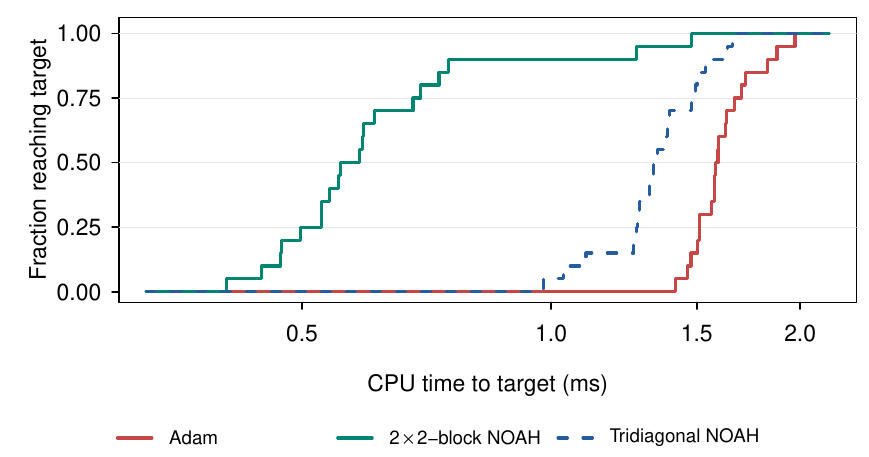}
\label{fig:logistic-timing}
\end{figure}

Both \textsc{noah} variants are faster on each of the 20 instances. Their reported median CPU times are approximately $64\%$ and $16\%$ lower than \textsc{adam}'s, respectively, with comparable training and test errors. Figure~\ref{fig:logistic-timing} shows the time-to-target comparison.

It goes without saying that this toy example does not establish general superiority. Data generation, factor safeguards, tuned parameters, and full training and test losses are given in \cite{lim2026noah}, together with more extensive experiments.

\section{Conclusion}

We motivate the parameters and steps in \textsc{adam} through the lens of \textsc{noah}. When viewed in this manner, various potential ways to enhance \textsc{adam} practically suggest themselves. Whether these enhanced variants of \textsc{adam} are indeed better in real-world, extreme-scale applications remains to be seen. The value of this article is mainly pedagogical: If nothing else, it provides a pretext to revisit some old numerical wisdoms under the new light of \textsc{adam}, which could make for a good, timely example when teaching these principles in a classroom setting.


\enlargethispage{2\baselineskip}

\end{document}